\documentclass[11pt, dvipdfmx]{article} 

	\usepackage{amsmath, amssymb, amsthm, amscd, amsfonts}
	\usepackage{enumerate, mathrsfs} 
	\usepackage{tikz} 
	\usetikzlibrary{cd} 

	\newtheorem{theorem}{Theorem}[section] 
	\newtheorem{proposition}[theorem]{Proposition} 
	\newtheorem{lemma}[theorem]{Lemma} 
	\newtheorem{corollary}[theorem]{Corollary} 
	\theoremstyle{definition}

	\newtheorem{example}[theorem]{Example}

	\newcommand{\N}{\mathbb{N}}		
	\newcommand{\Z}{\mathbb{Z}}			
	\newcommand{\C}{\mathbb{C}}		
	\newcommand{\A}{\mathcal{A}}		
	\newcommand{\B}{\mathcal{B}}		
	\newcommand{\CC}{\mathcal{C}}		
	\newcommand{\DD}{\mathcal{D}}		
	\renewcommand{\O}{\mathcal{O}}		
	\newcommand{\I}{\mathcal{I}}			
	\renewcommand{\H}{\mathcal{H}}		
	\newcommand{\M}{\mathcal{M}}		
	\newcommand{\norm}[1]{\left\lVert#1\right\rVert}		
	\newcommand{\innpr}[2]{\left\langle#1,#2\right\rangle}	

	\DeclareMathOperator{\id}{id}			
	\DeclareMathOperator{\orb}{orb}		
	\DeclareMathOperator{\im}{Im}		
	\DeclareMathOperator{\Span}{span}	
	\DeclareMathOperator{\Lat}{Lat}		

	\title{	Representations of the Cuntz Algebra \\ 
			Associated with Certain $q x{+}r$ Problems} 
	\author{	Takehiko Mori\footnote{ORCID:0000-0001-6448-8293}\\ 
			Department of General Education \\
			Salesian Polytechnic \\ 
			Machida, Tokyo 194-0215, Japan} 
	\date{}

\begin{document} 

	\maketitle

	\begin{abstract} 
		This paper investigates the $q x{+}r$ minimality problems, a generalization of the $3 x{+}1$ problem 
		(also known as the Collatz conjecture). 
		We construct $C^{*}$-algebras on separable Hilbert spaces associated with dynamical systems on 
		discrete phase spaces, and prove that their bicommutants are purely atomic, 
		multiplicity-free, and of Type I whenever the transformation maps satisfy 
		the total uniqueness condition. 
		Focusing on $q x{+}r$ functions that satisfy this condition, we formulate a dynamical generalization of 
		the $3 x{+}1$ problem and analyze it via these $C^{*}$-algebras and their bicommutants.
		In particular, for every non-Wieferich number $q$, we describe the problem in terms of 
		representations of the Cuntz algebra $\O_{2}$. 
		As a byproduct of this operator-algebraic analysis, we obtain a characterization of Mersenne numbers. 
	\end{abstract}

	\section*{Introduction} 

		Research into $C^{*}$-algebras has long been intertwined with 
		topological dynamical systems, particularly those given by compact Hausdorff spaces equipped with 
		homeomorphisms. 
		For such systems, as well as for more general group actions, one can construct associated 
		$C^{*}$-algebras known as crossed product algebras.
		Archbold and Spielberg introduced the notion of topological freeness for 
		$C^{*}$-dynamical systems in \cite{AS94PEMS}, proving that for any abelian $C^{*}$-algebra, 
		the crossed product is simple if and only if the action is minimal, topologically free, 
		and regular. 
		In another direction, Cuntz \cite{Cu77CMP} investigated $\O_{n}$, the universal $C^{*}$-algebra 
		generated by isometries $s_{1},s_{2},\cdots,s_{n}$ satisfying the relations 
		\begin{enumerate}[(i)] 
			\item $\sum_{i=1}^{n} s_{i}s_{i}^{*}=I$, and 
			\item $s_{i}^{*}s_{j}=\delta_{i,j}I$ where $1 \leq i,j \leq n$. 
		\end{enumerate} 
		where $I$ is the unit of the algebra and $\delta_{i,j}$ is the Kronecker delta ($\delta_{i,j}=1$ if $i=j$ and 
		$\delta_{i,j}=0$ if $i \neq j$. 
		Cuntz showed that $\O_{n}$ is a separable, simple, and purely infinite $C^{*}$-algebra, and 
		that for any collection of isometries $S_{1}, S_{2},\cdots,S_{n} \in \B(\H)$ on a Hilbert space $\H$ 
		satisfying the same relations, the $C^{*}$-algebra $C^{*}(S_{1},S_{2},\cdots,S_{n})$ they generate is 
		canonically isomorphic to $\O_{n}$. 
		Subsequently, Cuntz and Krieger \cite{CK80IM} studied the universal $C^{*}$-algebras arising from 
		topological Markov shifts generated by partial isometries, establishing their simplicity and computing 
		their K-theory. 
		Matsumoto \cite{Ma10PJM} later introduced continuous orbit equivalence for one-sided topological 
		Markov shifts, showing that two irreducible one-sided topological Markov shifts are 
		continuously orbit equivalent if and only if there exists a diagonal-preserving 
		isomorphism between their associated Cuntz--Krieger algebras; this result was further extended by  
		Matsumoto and Matui in \cite{MM14KJM}.

		In recent years, a novel connection has emerged between number-theoretic dynamical systems and 
		operator algebras. 
		In \cite{Mo25AOT}, the author formulated the Collatz 
		conjecture---a long-standing unsolved problem in number theory, also known as 
		the $3 x{+}1$ problem---in operator-algebraic terms. 
		The Collatz map (or $3 x{+}1$ function) $f:\N \to \N$ is defined by $f(n) = 3 n+1$ for odd $n$ and 
		$f(n)=n/2$ for even $n$, where $\N$ denotes the set of all positive integers. 
		The conjecture asserts that repeated iteration of $f$ eventually reaches $1$ for every $n \in \N$. 
		A natural generalization is the $q x{+}r$ function, where $q$ and $r$ are positive odd integers. 
		Crandall \cite{Cr78MC} conjectured that, for $q > 1$, the statement that 
		every positive integer reaches $1$ under iteration of the $q x{+}r$ function fails except when 
		$(q,r)=(3,1)$. 
		Franco and Pomerance \cite{FP95MC} proved that Crandall's conjecture holds for 
		infinitely many values of $q$. 
		Regarding the original Collatz map, Tao \cite{Ta22FMP} showed that almost all orbits attain 
		almost bounded values in the sense of logarithmic density, while recent computational verification 
		confirms the conjecture for all positive integers up to $2^{71}$ \cite{Ba25JS}. 
		From an operator-algebraic perspective, it was shown in \cite{Mo25AOT} that the conjecture is 
		equivalent to the irreducibility of an associated $C^{*}$-algebra, and moreover to the irreducibility of 
		a concrete representation of the Cuntz algebra $\O_{2}$. 
		In \cite{Mo26AFA}, we introduced a different generalization of the Collatz conjecture, termed 
		the ``$q x{+}r$ problem,'' together with the total uniqueness condition for transformation maps. 
		We proved that the $q x{+}r$ function satisfies this condition, under which the lattice of 
		all invariant sets of the dynamical system is isomorphic to the lattice of all reducing subspaces of 
		the corresponding $C^{*}$-algebra (see \cite{Mo26AFA}).

		In this paper, we further develop this interplay between arithmetic dynamical systems and 
		operator algebras. 
		We construct $C^{*}$-algebras on complex Hilbert spaces induced by discrete dynamical systems, 
		a prime example being the pair $(\N,f)$ consisting of $\N$ and the Collatz map. 
		We prove that whenever the transformation map satisfies the total uniqueness condition, 
		the von Neumann algebra obtained as the bicommutant of the associated $C^{*}$-algebra is 
		purely atomic, of Type I, and multiplicity-free. 
		We then analyze the Collatz conjecture and its $q x{+}r$ generalization using representations of 
		the Cuntz algebra $\O_{2}$. 
		Specifically, for every non-Wieferich number $q$, we construct a representation of $\O_{2}$ 
		associated with the $q x{+}1$ problem. 
		As a byproduct of this representation-theoretic framework, we obtain an operator-algebraic 
		characterization of Mersenne numbers.

		The remainder of this paper is organized as follows. 
		Section $1$ reviews the construction of $C^{*}$-algebras from dynamical systems on 
		discrete phase spaces. 
		Section $2$ establishes one of our main results: for dynamical systems satisfying 
		the total uniqueness condition, the associated von Neumann algebras are 
		purely atomic, of Type I, and multiplicity-free. 
		Section $3$ derives an isomorphism between the complete lattices of 
		invariant sets in dynamical systems linked by commutative diagrams and 
		for induced Poincar\'{e} maps. 
		Section $4$ analyzes the $q x{+}r$ minimality problem and reduces it to the case $r=1$. 
		Section $5$ constructs a representation of the Cuntz algebra 
		associated with the $q x{+}1$ problem for every non-Wieferich number $q$. 
		Finally, Section $6$ provides an operator-algebraic characterization of 
		Mersenne numbers using these representations.

	\section{Preliminaries} 

		This section provides an overview of the terms and results that will be 
		referenced in later sections. 
		Some terms introduced in previous studies \cite{Mo25AOT}, 
		\cite{Mo26AFA} have been replaced with more precise alternatives.

		\subsection{The $3 x{+}1$ problem and its generalizations}

			For iteration of the $3 x{+}1$ function (or the Collatz map) 
			$f:\N \to \N$ defined by 
			\begin{align*} 
				f(n)= 
				\begin{cases} 
					3n+1,	&	n \equiv 1 \pmod{2}, \\ 
					n/2,		&	n \equiv 0 \pmod{2}, 
				\end{cases} 
			\end{align*} 
			there is a loop $1,4,2,1$. 
			The $3 x{+}1$ problem (or the Collatz conjecture) states that, for 
			every $n \in \N$, there exists an $m \in \N$ satisfying $f^{m}(n)=1$.

			Let $q,r$ be positive odd integers. 
			The $q x{+}r$ function $f_{q,r}:\N \to \N$ is defined as follows: 
			\begin{align*} 
				f_{q,r}(n)= 
				\begin{cases} 
					q n+r,	&	n \equiv 1 \pmod{2}, \\ 
					n/2,		&	n \equiv 0 \pmod{2}. 
				\end{cases} 
			\end{align*} 
			For example, assume that $(q,r)=(5,1)$. 
			There are two loops $1,6,3,16,8,4,2,1$ 
			and $13,66,33,166,83,416,208,104,52,26,13$ for the $5 x{+}1$ function.

			The $q x{+}r$ problem \cite{Cr78MC} is a generalization of 
			the $3 x{+}1$ problem which asks whether, for every $n \in \N$, 
			there is an $m \in \N$ satisfying $f_{q,r}^{m}(n)=1$. 
			With $q>1$, Crandall conjectured that the previous statement is false; 
			except in the case $(q,r)=(3,1)$. 
			If $r>1$, then $f_{q,r}^{m}(r)$ is a multiple of $r$, and hence 
			$f_{q,r}^{m}(r) \neq 1$ for every $m \in \N$.

			For the case $r=1$, Franco and Pomerance \cite{FP95MC} proved 
			that Crandall's conjecture is true for every Wieferich number $q$. 
			The notion of Wieferich numbers is a generalization of 
			Wieferich primes. 
			Let $l(q)$ denote the order of $2$ mod $q$ in $(\Z/q\Z)^{\times}$. 
			When $q$ and $(2^{l(q)}-1)/q$ are not relatively prime, 
			$q$ is called a Wieferich number.

			For the pair of a general non-Wieferich number $q$ and $r=1$, 
			Crandall's conjecture is unresolved. 
			In later sections, we construct and analyze the representation of 
			the Cuntz algebra associated with the $q x{+}1$ function for every 
			non-Wieferich number $q$.

		\subsection{Discrete dynamical systems and the Poincar\'{e} maps} 

			We call a discrete dynamical system a pair consisting of 
			a nonempty set $X$, which does not need to have a topology, 
			and a map $f$ on $X$.

			The (forward) orbit of $x \in X$ with respect to $f$ is 
			defined as follows: 
			\begin{align*} 
				\orb(x;f)=\{f^{n}(x) \mid n=0,1,2,\cdots\}. 
			\end{align*} 
			When 
			\begin{align*} 
				\orb(x;f) \cap \orb(y;f) \neq \emptyset, 
			\end{align*} 
			we will write $x \sim y$. 
			Since $f$ is a map on $X$, two orbits that intersect must coincide from that point onward, 
			so the relation $\sim$ is an equivalence relation on $X$. 
			The equivalence class of an element $x$ in  $X$ is denoted by $[x]$.

			A subset $K$ of $X$ is said to be an $f$-invariant set 
			if both $f(K)$ and $f^{-1}(K)$ are subsets of $K$. 
			We call $K$ a trivial $f$-invariant set when $K=\emptyset$ or $K=X$. 
			If there are no nontrivial $f$-invariant sets, then we say 
			that $(X,f)$ is minimal. 
			The family of all $f$-invariant sets is a complete lattice under 
			the inclusion order and is denoted by $\Lat(X,f)$.

			In this study, we consider the notion of the Poincar\'{e} maps for 
			discrete dynamical systems. 
			The concept of Poincar\'{e} (or first-return) maps comes from 
			continuous dynamical systems and gives rise to 
			discrete dynamical systems. 
			Let $\Sigma$ be a nonempty subset of $X$. 
			Define $\Sigma' \subseteq \Sigma$ as follows: 
			\begin{align*} 
				\Sigma'=\{x \in \Sigma \mid f^{n}(x) \in \Sigma \text{ for 
				some $n \in \N$}\}. 
			\end{align*} 
			The return time of an $x \in \Sigma'$, denoted by $\tau(x)$, is 
			defined as the minimum positive integer 
			such that $f^{\tau(x)}(x) \in \Sigma$. 
			The Poincar\'{e} (or first-return) map for $f$ on $\Sigma$ is the map 
			$P:\Sigma' \to \Sigma$ defined by 
			\begin{align*} 
				P(x)=f^{\tau(x)}(x). 
			\end{align*} 
			Note that the pair $(\Sigma,P)$ is also a discrete dynamical system 
			when $\Sigma'=\Sigma$. 
			Assume that $\Sigma'=\Sigma$ throughout the rest of this subsection. 
			The following holds for the dynamical system $(\Sigma,P)$.

			\begin{lemma} \label{LemSig} 
				For every $x \in \Sigma$, $\orb(x;P)=\orb(x;f) \cap \Sigma$. 
				In particular, for every $x \in \Sigma$, 
				$\Sigma \cap [x]$ is the equivalence class of $x$ in 
				$\Sigma/\sim$. 
			\end{lemma} 

			\begin{proof} 
				According to the definition of the Poincar\'{e} map, 
				$\orb(x;P) \subseteq \orb(x;f) \cap \Sigma$. 
				Suppose $y \in \orb(x;f) \cap \Sigma$. 
				If $y=x$, then $y \in \orb(x;P)$. 
				Assume that $y=f^{m}(x)$ where $m \in \N$. 
				If $m=\tau(x)$, then $y=f^{\tau(x)}(x)=P(x)$ and $y \in \orb(x;P)$. 
				When $m>\tau(x)$, let $l < m$ be the maximum integer 
				such that $f^{l}(x) \in \orb(x;P)$. 
				This implies that 
				\begin{align*} 
					f^{l+1}(x), f^{l+2}(x), \cdots, f^{m-1}(x) \notin \orb(x;P). 
				\end{align*} 
				Thus, $y=f^{m}(x)=P(f^{l}(x))$. 
				Since $f^{l}(x) \in \orb(x;P)$, it follows that $y \in \orb(x;P)$. 
				Therefore, $\orb(x;P) \supseteq \orb(x;f) \cap \Sigma$. 
				We obtain $\orb(x;P)=\orb(x;f) \cap \Sigma$. 

				Since $\orb(x;P)=\orb(x;f) \cap \Sigma$ for every 
				$x \in \Sigma$, the following are equivalent where $x,y \in \Sigma$: 
				\begin{enumerate}[(i)] 
					\item $\orb(x;P) \cap \orb(y;P)=\emptyset$; 
					\item $\orb(x;f) \cap \orb(y;f)=\emptyset$. 
				\end{enumerate} 
				Hence, for every $x \in \Sigma$, $\Sigma \cap [x]$ is 
				the equivalence class of $x$ in $\Sigma/\sim$. 
			\end{proof}

		\subsection{Construction of $C^{*}$-algebras} 

			Let $x \in X$. 
			The equivalence class $[x]$ is countable and 
			$f$-invariant (\cite[Lemma 1.3]{Mo26AFA}). 
			Therefore, if $(X,f)$ is minimal, then $X$ must be countable. 
			For the remainder of this paper, we will assume that $X$ is countable 
			and $f$ satisfies the following boundedness condition: There are 
			mutually disjoint subsets $X_{1},X_{2},\cdots,X_{n}$ of $X$ such that 
			\begin{enumerate}[(i)] 
				\item $\bigcup_{i=1}^{n} X_{i} = X$; 
				\item $f|_{X_{i}}$ is an injection for every $1 \leq i \leq n$. 
			\end{enumerate} 
			This implies that the set $X$ is finitely partitioned in such a way 
			that the function $f$ acts as an injection on each part. 
			When 
			\begin{align*} 
				X 	= \N, \ 
				X_{1} = \{n \in \N \mid n \equiv 1 \pmod{2}\}, \ 
				X_{2} = \{n \in \N \mid n \equiv 0 \pmod{2}\}, 
			\end{align*} 
			and $f=f_{q,r}$, then $X_{1}$ and $X_{2}$ are mutually disjoint, 
			$X=X_{1} \cup X_{2}$, and $f_{q,r}|_{X_{1}}, f_{q,r}|_{X_{2}}$ are injections. 
			Hence, the $q x{+}r$ function satisfies the boundedness condition.

			Let $\H$ be a Hilbert space over $\C$ with a completely orthonormal 
			system (abbreviated as a C.O.N.S.) $\{e_{x}\}_{x \in X}$. 
			For every $1 \leq i \leq n$, define $T_{i}$ in $\B(\H)$ as follows: 
			\begin{align*} 
				T_{i}e_{x}= 
				\begin{cases} 
					e_{f(x)},	&	x \in X_{i}, \\ 
					0,		&	x \notin X_{i}. 
				\end{cases} 
			\end{align*} 
			Let $\A=C^{*}(T_{1},T_{2},\cdots,T_{n})$, the $C^{*}$-algebra 
			generated by $T_{1} ,T_{2},\cdots,T_{n}$.

			Let $\M$ be a subspace of $\H$. 
			We say that $\M$ is a reducing subspace for $\A$ if 
			\begin{align*} 
				T\M, T^{*}\M \subseteq \M 
			\end{align*} 
			for every $T \in \A$. 
			When $\M=\{0\}$ or $\M=\H$, it is called a trivial reducing subspace. 
			In this study, the term ``reducing'' refers only to 
			topologically closed subspaces. 
			If $\A$ has no nontrivial reducing subspaces, then $\A$ is 
			said to be irreducible. 
			The family of all reducing subspaces for $\A$ is a complete 
			lattice under the inclusion order and is denoted by $\Lat\A$.

			For every dynamical system $(X,f)$ with boundedness condition and 
			an $f$-invariant set, $K$, the following subspace of $\H$: 
			\begin{align*} 
				\H_{K}=\overline{\Span\{e_{x} \mid x \in K\}}, 
			\end{align*} 
			is a reducing subspace for $\A$. 
			It follows that the map $\eta:K \mapsto \H_{K}$, where $K$ is 
			an $f$-invariant set, is an order-preserving injection from 
			$\Lat(X,f)$ to $\Lat\A$ (see \cite[Theorem 2.8]{Mo26AFA}). 
			The image of each nontrivial $f$-invariant set under $\eta$ is 
			also nontrivial. 
			Therefore, if $\A$ is irreducible, then $(X,f)$ is minimal.

			For every $x \in X$ and $m \in \N$, there is a unique $\hat{x}_{m} \in 
			\{1,2,\cdots,n\}$ such that $f^{m-1}(x)$ is in $X_{\hat{x}_{m}}$. 
			We say that $f$ satisfies the total uniqueness condition when the map 
			\begin{align*} 
				X \ni x \mapsto \hat{x}= 
				(\hat{x}_{1},\hat{x}_{2},\hat{x}_{3},\cdots) \in \{1,2,\cdots,n\}^{\N} 
			\end{align*} 
			is an injection. 
			This concept is analogous to the existence of Markov partitions for 
			hyperbolic dynamical systems and gives rise to 
			the associated symbolic dynamics.

			\begin{theorem}[{\cite[Theorem 4.3]{Mo26AFA}}]\label{ThmTotUniCon} 
				If $f$ satisfies the total uniqueness condition, 
				then the order-preserving map $\eta$ is a bijection. 
				In particular, for a dynamical system $(X,f)$ with the total uniqueness 
				condition, the system is minimal if and only if $\A$ is irreducible. 
			\end{theorem}

	\section{Construction of von Neumann Algebras} 

		In this section, we show that the von Neumann algebra associated with 
		a dynamical system whose transformation map satisfies the total 
		uniqueness condition, is purely atomic, of Type I, and multiplicity-free. 
		Let $\A$ denote the $C^{*}$-algebra associated with $(X,f)$ and assume 
		that $f$ satisfies the total uniqueness condition.

		\begin{lemma} \label{LemOneRanPro} 
			For every $x \in X$, the orthogonal projection $p_{x} \in \B(\H)$ 
			such that $p_{x}\H=\Span\{e_{x}\}$ is an element of $\A''$. 
		\end{lemma} 

		\begin{proof} 
			Let $x$,$y \in X$ and let $\hat{x}=
			(\hat{x}_{1},\hat{x}_{2},\hat{x}_{3},\cdots)$, 
			$\hat{y}=(\hat{y}_{1},\hat{y}_{2},\hat{y}_{3},\cdots) \in 
			\{1,2,\cdots,n\}^{\N}$ where $f^{m-1}(x) \in X_{\hat{x}_{m}}$, 
			$f^{m-1}(y) \in X_{\hat{y}_{m}}$, respectively. 
			Because of the total uniqueness condition for $f$, if $x \neq y$, 
			then $\hat{x} \neq \hat{y}$. 
			It follows that 
			\begin{align*} 
				T_{\hat{x}_{1}}^{*}T_{\hat{x}_{2}}^{*} \cdots 
				T_{\hat{x}_{m}}^{*}T_{\hat{x}_{m}} \cdots 
				T_{\hat{x}_{2}}T_{\hat{x}_{1}}e_{y} 
				\xrightarrow{m \to \infty} \delta_{x,y}e_{y} 
			\end{align*} 
			for every $y \in X$. 
			Therefore, 
			\begin{align*} 
				T_{\hat{x}_{1}}^{*}T_{\hat{x}_{2}}^{*} \cdots 
				T_{\hat{x}_{m}}^{*}T_{\hat{x}_{m}} \cdots 
				T_{\hat{x}_{2}}T_{\hat{x}_{1}} 
				\xrightarrow[m \to \infty]{\text{SOT}} p_{x} 
			\end{align*} 
			and $p_{x} \in \A''$. 
		\end{proof}

		\begin{theorem}[Decomposition] \label{ThmvNAlg} 
			The von Neumann algebra $\A''$ is purely atomic, of Type I, and 
			multiplicity-free such that 
			\begin{align*} 
				\A'' \cong \prod_{[x] \in X/\sim}\B(\H_{[x]}) 
			\end{align*} 
			where $\H_{[x]}=\overline{\Span\{e_{y} \mid x \sim y\}}$ for 
			every $[x] \in X/\sim$. 
		\end{theorem} 

		\begin{proof} 
			First, we will prove that 
			\begin{align*} 
				\A'' \cong \prod_{[x] \in X/\sim}\B(\H_{[x]}). 
			\end{align*} 
			Let $x,y \in X$. If $x \sim y$, then there exist $l,m \in \N$ 
			such that $f^{l}(x)=f^{m}(y)$. 
			It follows that 
			\begin{align*} 
				T_{\hat{x}_{l}}T_{\hat{x}_{l-1}} \cdots T_{\hat{x}_{1}}e_{x} 
				=T_{\hat{y}_{m}}T_{\hat{y}_{m-1}} \cdots T_{\hat{y}_{1}}e_{y} 
			\end{align*} 
			and 
			\begin{align*} 
				(T_{\hat{y}_{m}}T_{\hat{y}_{m-1}} \cdots 
				T_{\hat{y}_{1}})^{*}T_{\hat{x}_{l}}T_{\hat{x}_{l-1}} \cdots 
				T_{\hat{x}_{1}}e_{x}=e_{y}. 
			\end{align*} 
			Then, the operator 
			\begin{align*} 
				p_{y}(T_{\hat{y}_{m}}T_{\hat{y}_{m-1}} \cdots 
				T_{\hat{y}_{1}})^{*}T_{\hat{x}_{l}}T_{\hat{x}_{l-1}} \cdots 
				T_{\hat{x}_{1}}p_{x} \in \A'' 
			\end{align*} 
			is a one-dimensional partial isometry, denoted by $v_{x,y}$, 
			such that $v_{x,y} e_{x}=e_{y}$. 
			This implies that $\A''|_{\H_{[x]}} \supseteq \B(\H_{[x]})$. 
			It is clear that $\A''|_{\H_{[x]}} \subseteq \B(\H_{[x]})$. 
			Thus, $\A''|_{\H_{[x]}}=\B(\H_{[x]})$. 
			Since $\H \cong \bigoplus_{[x] \in X/\sim}\H_{[x]}$ and 
			$\H_{[x]}$ is a reducing subspace of $\A''$, it follows that 
			\begin{align*} 
				\A'' \cong \prod_{[x] \in X/\sim}\A''|_{\H_{[x]}}= 
				\prod_{[x] \in X/\sim}\B(\H_{[x]}). 
			\end{align*} 
			Hence, $\A''$ is purely atomic and of Type I. 
			Let $p_{\H_{[x]}}$ be the orthogonal projection whose range is 
			$\H_{[x]}$ where $[x] \in X/\sim$. 
			Since 
			\begin{align*} 
				\A'= \overline{\Span\{p_{\H_{[x]}} \mid [x] \in X/\sim\}}^{\text{SOT}}
			\end{align*} 
			is commutative, $\A''$ is multiplicity-free. 
		\end{proof}

		\begin{corollary}[Factor] \label{CorMinFac} 
			$(X,f)$ is minimal if and only if $\A''$ is a factor. 
		\end{corollary} 

		\begin{proof} 
			According to Theorem \ref{ThmTotUniCon}, it suffices to show 
			that $\A$ is irreducible if and only if $\A''$ is a factor. 
			The following hold: 
			\begin{enumerate}[(i)] 
				\item $\A$ is irreducible $\iff$ $\A'=\C I$; 
				\item $\A''$ is a factor $\iff$ $\A' \cap \A''=\C I$, 
			\end{enumerate} 
			where $\C I=\{\lambda I \mid \lambda \in \C\}$.
			If $\A$ is irreducible, then $\A''$ is a factor. 
			When $\A''$ is reducible, the orthogonal projection onto $\H_{[x]}$ is 
			neither $0$ nor $I$ and is in $\A' \cap \A''$ for any $x \in X$. 
			It follows that $\A''$ is not a factor. 
			Therefore, if $\A''$ is a factor, then $\A$ is irreducible. 
		\end{proof}

	\section{Isomorphism between Complete Lattices} 

		In order to analyze the minimality of complicated dynamical systems such as the $q x{+}r$ map, 
		it is effective to reduce them to simpler subsystems via morphisms or Poincar\'{e} maps. 
		In this section, we define morphisms between the families of 
		all invariant sets of dynamical systems derived from arbitrary maps between 
		dynamical systems. 
		In particular, we provide isomorphisms for commutative diagrams and 
		the Poincar\'{e} maps of dynamical systems with boundedness condition.

		For each subset $K$ of $X$, let $[K]$ denote the following subset of $X$: 
		\begin{align*} 
			[K]=\{x' \in X \mid x' \sim x \text{ for some } x \in K\}. 
		\end{align*} 
		We can verify that $[K]$ is an $f$-invariant set for any $K \subseteq X$. 
		Let $x' \in [K]$ and let $x \in K$ such that $x' \sim x$. 
		Since $f(x') \sim x$ and $x'' \sim x' \sim x$ for all $x'' \in f^{-1}(x')$, 
		it follows that $f([K]) \subseteq [K]$ and $f^{-1}([K]) \subseteq [K]$. 
		Therefore, $[K]$ is an $f$-invariant set. 
		Given dynamical systems $(X,f)$ and $(Y,g)$, as well as 
		a map $\varphi$ from $X$ to $Y$, we define a map $\varphi_{*}$ from 
		the families of all $f$-invariant sets to $g$-invariant sets as follows: 
		\begin{align*} 
			\Lat(X,f) \ni K \mapsto \varphi_{*}(K)=[\varphi(K)] \in \Lat(Y,g). 
		\end{align*} 
		For every subset $K$ of $X$, the set $\varphi_{*}(K)=[\varphi(K)]$ is 
		a $g$-invariant set. 
		If $K$ and $L$ are $f$-invariant sets with $K \subseteq L$, 
		then $\varphi(K) \subseteq \varphi(L)$, and hence 
		$\varphi_{*}(K) \subseteq \varphi_{*}(L)$. 
		Therefore, $\varphi_{*}$ is order-preserving.

		Let $\CC$ denote the category of complete lattices, including 
		the families of all $f$-invariant sets and all reducing subspaces for 
		a $C^{*}$-algebra, with order-preserving maps as morphisms. 
		For dynamical systems $(X,f)$ and $(Y,g)$ with boundedness condition, 
		and a map $\varphi : X \to Y$, we call it a morphism when 
		\begin{align*} 
			x \sim x' \implies \varphi(x) \sim \varphi(x') 
		\end{align*} 
		for every $x, x' \in X$. 
		The identity map $\id_{X}$ is a morphism on the system $(X,\id_{X})$. 
		If $\varphi : X \to Y$ and $\psi : Y \to Z$ are morphisms between 
		dynamical systems, then so is $\psi \circ \varphi$. 
		Therefore, we can consider the category of dynamical systems with 
		boundedness condition and morphisms between them and let $\DD$ 
		denote this category.

		\begin{proposition}[Functor] 
			If an object $(X,f)$ in the category $\DD$ is mapped to $\Lat(X,f)$, 
			and a morphism $\varphi$ in the category $\DD$ is mapped to 
			$\varphi_{*}$, then this mapping is a functor from $\DD$ to $\CC$. 
		\end{proposition} 

		\begin{proof} 
			For any $(X,f)$, the family of all $f$-invariant sets forms a complete 
			lattice under the inclusion order and is therefore an object in $\CC$. 
			For any $f$-invariant set $K \subseteq X$, 
			\begin{align*} 
				(\id_{X})_{*}(K)	=[\id_{X}(K)]	=[K]	=K. 
			\end{align*} 
			Thus, the map $(\id_{X})_{*}$ is the identity map on the family of 
			all $f$-invariant sets.

			Let $(X,f)$, $(Y,g)$, and $(Z,h)$ be objects in $\DD$ 
			and $\varphi : X \to Y$ and $\psi : Y \to Z$ be morphisms in $\DD$, 
			and let $K$ be an $f$-invariant set. 
			Since $\varphi(K) \subseteq [\varphi(K)]$, it follows that 
			\begin{align*} 
				(\psi \circ \varphi)_{*}(K)	=[(\psi \circ \varphi)(K)] 
				\subseteq [\psi([\varphi(K)])]	=\psi_{*}(\varphi_{*}(K)). 
			\end{align*} 
			If $z \in \psi_{*}(\varphi_{*}(K))$, then there exists 
			$y \in \varphi_{*}(K)$ such that $z \sim \psi(y)$. 
			Similarly, there exists an $x \in K$ such that $y \sim \varphi(x)$. 
			Due to the definition of morphisms, we have 
			that $z \sim \psi(\varphi(x))$. 
			Therefore, $z \in [(\psi \circ \varphi)(K)]$. 
			It holds that $(\psi \circ \varphi)_{*} = \psi_{*} \circ \varphi_{*}$.

			As the above discussion shows, the mapping is a functor. 
		\end{proof}

		\begin{lemma} \label{LemIso} 
			$\varphi_{*}$ is an isomorphism if and only if the following 
			conditions hold: 
			\begin{enumerate}[(i)] 
				\item $x \sim x'$ implies that $\varphi(x) \sim \varphi(x')$ for 
				every $x,x' \in X$; 
				\item $x \not\sim x'$ implies 
				that $\varphi(x) \not\sim \varphi(x')$ for every $x,x' \in X$; 
				\item $[\varphi(X)]=Y$. 
			\end{enumerate} 
			Thus, if these conditions are met, $\Lat(X,f)$ and 
			$\Lat(Y,g)$ are isomorphic. 
		\end{lemma} 

		\begin{proof} 
			First, we will prove that if condition $(ii)$ is satisfied, 
			then the map $\varphi_{*}$ is an injection. 
			Let $K$ and $K'$ be two $f$-invariant sets such that $K \neq K'$. 
			Assume $(ii)$. 
			Suppose $x \in K \backslash K'$. 
			If $x \sim x'$ for some $x' \in K'$, then there exist $k,l \in \N$ 
			such that 
			\begin{align*} 
				f^{k}(x)=f^{l}(x'). 
			\end{align*} 
			It follows that $x \in f^{-k}(f^{l}(K')$. 
			Since $K'$ is an $f$-invariant set, $f^{-k}(f^{l}(K') \subseteq K$. 
			Therefore, $x \in K'$. 
			This is a contradiction. 
			Therefore, $x \not\sim x'$ for all $x' \in K'$. 
			By the assumption of $(ii)$, for every $x' \in K'$, 
			\begin{align*} 
				\varphi(x) \not\sim \varphi(x') 
			\end{align*} 
			Consequently, $\varphi(x) \notin \varphi_{*}(K')$; 
			and $\varphi_{*}(K) \neq \varphi_{*}(K')$. 
			Therefore, $\varphi_{*}$ is an injection. 
			To prove the converse, assume that the map $\varphi_{*}$ is 
			an injection and that $x \not\sim x'$ for some $x,x' \in X$. 
			Since $[x] \neq [x']$, it follows that 
			\begin{align*} 
				\varphi_{*}([x]) \neq \varphi_{*}([x']). 
			\end{align*} 
			Therefore, $\varphi(x) \not\sim \varphi(x')$. 
			Thus, $(ii)$ holds.

			Secondly, we will show that, under conditions $(i)$ and $(iii)$, 
			the map $\varphi_{*}$ is a surjection. 
			Assume that $L$ is a $g$-invariant set and that conditions $(i)$ 
			and $(iii)$ hold. 
			Let $K=\varphi^{-1}(L)$ and $x \in K$. 
			By the assumption $(i)$ and the fact that $f(x) \sim x$, 
			it follows that $\varphi(f(x)) \sim \varphi(x)$. 
			Since $L$ is a $g$-invariant set, $\varphi(f(x)) \in L$. 
			Since $K=\varphi^{-1}(L)$, it follows that $f(x) \in K$. 
			For any $x' \in f^{-1}(x)$, $x' \sim x$, and therefore, 
			$\varphi(x') \sim \varphi(x) \in L$. 
			This implies that $\varphi(x') \in L$ and $x' \in K$. 
			Therefore, $K$ is an $f$-invariant set. 
			Since $L$ is a $g$-invariant set and $\varphi(K) \subseteq L$, 
			it follows that $[\varphi(K)] \subseteq L$. 
			According to assumption $(iii)$, for every $y \in L$, there is 
			an $x \in X$ such that $y \sim \varphi(x)$. 
			Then, $\varphi(x) \in L$ and $x \in \varphi^{-1}(L)=K$. 
			Therefore, $y \in [\varphi(K)]$. 
			Hence, $L=[\varphi(K)]$. 
			Thus, it can be concluded that the map $\varphi_{*}$ is a surjection. 
			Assume that $\varphi_{*}$ is a surjection. 
			If there exists a $y \in Y$ such that $y \not\sim \varphi(x)$ for all 
			$x \in X$, then $\varphi_{*}(K) \neq [y]$ for all $f$-invariant sets $K$. 
			This is a contradiction. 
			Therefore, $(iii)$ holds.

			Finally, we prove that $(i)$ holds if $\varphi_{*}$ is a bijection. 
			Assume that $\varphi_{*}$ is a bijection and there are $x,x'$ in $X$ 
			such that $x \sim x'$ and $\varphi(x) \not\sim \varphi(x')$. 
			Then, $[\varphi(x)] \cap [\varphi(x')]=\emptyset$. 
			Since $\varphi_{*}$ is a bijection, $\varphi_{*}^{-1}([\varphi(x)])$ is 
			an $f$-invariant set. 
			Let $K=\varphi_{*}^{-1}([\varphi(x)])$. 
			\begin{align*} 
				K 
				&=\varphi_{*}^{-1}([\varphi(x)]) 
				=\{z \in X \mid \varphi(z) \in [\varphi(x)]\} \\ 
				&=\{z \in X \mid \varphi(z) \sim \varphi(x)\}. 
			\end{align*} 
			Since $\varphi_{*}$ is an injection if and only if the condition $(ii)$ holds, 
			\begin{align*} 
				\{z \in X \mid \varphi(z) \sim \varphi(x)\} 
				\subseteq \{z \in X \mid z \sim x\}=[x]. 
			\end{align*} 
			Therefore, $K \subseteq [x]$. 
			It is clear that $x \in K$, and hence $[x] \subseteq K$. 
			Since $x' \in [x]$ and $K=\{z \in X \mid \varphi(z) \sim \varphi(x)\}$, 
			it holds that $\varphi(x') \sim \varphi(x)$. 
			This is a contradiction. 
			Therefore, $(i)$ holds. 
		\end{proof}

		\begin{theorem}[Isomorphism with commutative diagram]\label{ThmIsoComDia} 
			If there exists an injection $\varphi:X \to Y$ such that 
			$[\varphi(X)]=Y$ and the following diagram is commutative: 
			\[\begin{tikzcd}
				X	\arrow[r,"\varphi"]	\arrow[d,"f"]	& Y \arrow[d,"g"] \\ 
				X	\arrow[r,"\varphi"]				& Y 
			\end{tikzcd}\] 
			that is, $\varphi \circ f=g \circ \varphi$, 
			then $\Lat(X,f)$ and $\Lat(Y,g)$ are isomorphic. 
		\end{theorem} 

		\begin{proof} 
			We will see that $\varphi$ satisfies the conditions of 
			Lemma \ref{LemIso}.

			Let $x,x' \in X$. 
			If  $x \sim x'$, then there exist $m,n \in \N$ 
			such that $f^{m}(x)=f^{n}(x')$. 
			Therefore, 
			\begin{align*} 
				g^{m}(\varphi(x))=\varphi(f^{m}(x))
				=\varphi(f^{n}(x'))=g^{n}(\varphi(x')). 
			\end{align*} 
			Thus, $\varphi(x) \sim \varphi(x')$. 
			Conversely, if $\varphi(x) \sim \varphi(x')$, then there exist 
			$m,n \in \N$ such that $g^{m}(\varphi(x))=g^{n}(\varphi(x'))$ and 
			\begin{align*} 
				\varphi(f^{m}(x))=g^{m}(\varphi(x))
				=g^{n}(\varphi(x'))=\varphi(f^{n}(x')). 
			\end{align*} 
			Since $\varphi$ is injective, $f^{m}(x)=f^{n}(x')$. 
			Therefore, $x \sim x'$.

			Given the assumption that $[\varphi(X)]=Y$, the conditions in 
			Lemma \ref{LemIso} hold, and hence the map $\varphi_{*}$ is 
			an isomorphism between $\Lat(X,f)$ and $\Lat(Y,g)$. 
		\end{proof}

		Let $\Sigma$ be a nonempty subset of $X$ and let $P$ be 
		the Poincar\'{e} map for $f$ on $\Sigma$. 
		Assume that $P$ is defined on the whole $\Sigma$.

		\begin{theorem}[Isomorphism with the Poincar\'{e} map]\label{ThmIsoPoiMap} 
			If $[\Sigma]=X$, then $\Lat(\Sigma,P)$ and $\Lat(X,f)$ are isomorphic. 
		\end{theorem} 

		\begin{proof} 
			Let $\iota: \Sigma \to X$ be the inclusion map 
			such that $\iota(x)=x$ for all $x \in \Sigma$. 
			We will show that the map satisfies the conditions in 
			Lemma \ref{LemIso}.

			According to the assumption that $[\Sigma]=X$, for every $y \in X$, 
			there exists an $x \in \Sigma$ such that $\iota(x) \sim y$. 
			Suppose that $x,x' \in \Sigma$. 
			If $x \sim x'$ in $\Sigma$, then there exist $m,n \in \N$ such that 
			\begin{align*} 
				P^{m}(x)=P^{n}(x'). 
			\end{align*} 
			This implies that $\iota(x) \sim \iota(x')$ in $X$. 
			Conversely, if we assume that there exist $m,n \in \N$ such that 
			$f^{m}(x)=f^{n}(x')$, then $\iota(x) \sim \iota(x')$. 
			Since $x \in \Sigma$ and the image of any element in $\Sigma$ by 
			$P$ is also in $\Sigma$, there exists a $k \in \N$ such that 
			$f^{m+k}(x)=f^{n+k}(x') \in \Sigma$. 
			Due to Lemma $1.1$, it follows that 
			\begin{align*} 
				\orb(x;P)=\orb(x;f) \cap \Sigma \ni f^{m+k}(x) 
				=f^{n+k}(x') \in \orb(x';f) \cap \Sigma = \orb(x';P). 
			\end{align*} 
			Thus, $x \sim x'$. 
			Then, the conditions of Lemma \ref{LemIso} hold, so the map 
			$\iota_{*}$ is an isomorphism between $\Lat(\Sigma,P)$ 
			and $\Lat(X,f)$. 
		\end{proof}

	\section{Analysis of the $q x{+}r$ Problems} 

		In this section, we consider the following $q x{+}r$ minimality problem: 
		for given positive odd integers $q$ and $r$, is $(\N,f_{q,r})$ minimal? 
		In some cases, the dynamical systems are not minimal. 
		Furthermore, whether the remaining cases are minimal depends entirely on 
		the $r=1$ cases.

		If $(\N,f_{q,r})$ is not minimal, then Crandall's conjecture is 
		true in the case $(q,r)$. 
		However, it is unclear whether the converse is true. 
		This is because, for a function $f:\N \to \N$, it is still possible 
		that $(\N,f)$ is minimal even if there exists an $n \in \N$ 
		such that $f^{m}(n) \neq 1$ for all $m \in \N$. 
		For example, define $f:\N \to \N$ as follows: 
		\begin{align*} 
			f(n)= 
			\begin{cases} 
				2,	&	1 \leq n \leq 2, \\ 
				n-1,	&	2 < n, 
			\end{cases} 
		\end{align*} 
		where $n \in \N$. 
		In this case, for every $m,n \in \N$, $f^{m}(n) \neq 1$. 
		However, since $n \sim 2$ for all $n$, $(N,f)$ is still minimal.

		Unless otherwise specified, it is assumed that $q,r>1$. 
		Let $\gcd(q,r)$ be the greatest common divisor of $q$ and $r$.

		\begin{lemma} 
			If $\gcd(q,r)=1$, then $(\N,f_{q,r})$ is not minimal. 
		\end{lemma} 

		\begin{proof} 
			Let $n$ be a positive integer such that $n$ and $r$ are 
			relatively prime. 
			If $n$ is odd, then 
			\begin{align*} 
				f_{q,r}(n)=q n+r 
			\end{align*} 
			and $r$ are relatively prime. 
			If $n$ is even, then $f_{q,r}(n)=n/2$ and $r$ are also relatively prime. 
			Therefore, $f_{q,r}^{m}(n)$ and $r$ are relatively prime for every 
			$m \in \N$.

			On the other hand, if $l$ is a multiple of $r$, then $f_{q,r}^{k}(l)$ is 
			also a multiple of $r$ for all $k \in \N$. 
			Therefore, $\orb(n;f_{q,r}) \cap \orb(l;f_{q,r}) = \emptyset$. 
			Hence, $(\N,f_{q,r})$ is not minimal. 
		\end{proof}

		\begin{lemma} \label{ThmGCD} 
			If $r'=r/\gcd(q,r)$, then $\Lat(\N,f_{q,r'})$ and $\Lat(\N,f_{q,r})$ are 
			isomorphic. 
		\end{lemma} 

		\begin{proof} 
			We will use the result of Theorem \ref{ThmIsoComDia}. 
			Define $\varphi : \N \to \N$ by $\varphi(n)=\gcd(q,r) n$. 
			Then, $\varphi$ is injective. 
			Now, let us verify that $\varphi \circ f_{q,r'} = f_{q,r} \circ \varphi$. 
			When $n$ is an even number, $\varphi(n)$ is also an even number. 
			Therefore, 
			\begin{align*} 
				\varphi(f_{q,r'}(n)) =\varphi(n/2) =\gcd(q,r) n/2 
				=f_{q,r}(\gcd(q,r) n) =f_{q,r}(\varphi(n)). 
			\end{align*} 
			When $n$ is an odd number, $\varphi(n)$ is also an odd number. 
			Thus, 
			\begin{align*} 
				\varphi(f_{q,r'}(n)) &=\varphi(q n+r') 
				=\gcd(q,r)(q n+r') =\gcd(q,r)q n+\gcd(q,r)r' \\
				&=q(\gcd(q,r) n)+\gcd(q,r)r' =q(\gcd(q,r) n)+r \\
				&=f_{q,r}(\gcd(q,r) n) =f_{q,r}(\varphi(n)). 
			\end{align*} 
			It follows that $\varphi \circ f_{q,r'} = f_{q,r} \circ \varphi$. 
			Furthermore, for every positive odd integer $n$, 
			$f_{q,r}(n)=q n+r=\gcd(q,r)((q/\gcd(q,r))n+r') \in \varphi(\N)$. 
			This implies that for every $n \in \N$, 
			\begin{align*} 
				f_{q,r}^{m}(n) \in \varphi(\N) 
			\end{align*} 
			for some $m \in \N$. 
			Therefore, $[\varphi(\N)]=\N$. 
			According to Theorem \ref{ThmIsoComDia}, 
			$\Lat(\N,f_{q,r'})$ and $\Lat(\N,f_{q,r})$ are isomorphic. 
		\end{proof}

		\begin{theorem}[The $q x{+}r$ problem] \label{ThmQXR} 
			\begin{enumerate}[(i)] 
				\item If a prime factor of $r$ is not a prime factor of $q$, 
				then $(\N,f_{q,r})$ is not minimal. 
				\item If every prime factor of $r$ is a prime factor of $q$, 
				then $\Lat(\N,f_{q,1})$ and $\Lat(\N,f_{q,r})$ are isomorphic. 
			\end{enumerate} 
		\end{theorem} 

		\begin{proof} 
			Define the sequence $\{r_{n}\}_{n \in \N}$ inductively as follows: 
			let $r_{1}=r$ and 
			\begin{align*} 
				r_{n}=\frac{r_{n-1}}{\gcd(q,r_{n-1})} 
			\end{align*}
			for all $n > 1$.

			Assume that a prime factor of $r$ is not a prime factor of $q$. 
			Since $r$ is finite and $\gcd(q,r_{k-1})>1$ whenever $q$ and $r_{k-1}$ share 
			a prime factor, there exists an $n \in \N$ such that $\gcd(q,r_{n})=1$ and 
			$r_{n} \neq 1$. 
			Hence, $(\N,f_{q,r_{n}})$ is not minimal. 
			According to the previous lemma, $\Lat(\N,f_{q,r_{m+1}})$ and 
			$\Lat(\N,f_{q,r_{m}})$ are isomorphic for every $m \in \N$. 
			Therefore, $(\N,f_{q,r})=(\N,f_{q,r_{1}})$ is not minimal. 
			We obtain $(i)$.

			If every prime factor of $r$ is a prime factor of $q$, 
			then there exists an $n \in \N$ such that $r_{n}=1$. 
			Thus, $\Lat(\N,f_{q,1})$ and $\Lat(\N,f_{q,r})$ are isomorphic, 
			and $(ii)$ holds. 
		\end{proof}

		The previous theorem implies that, if the Collatz conjecture 
		holds, then $(\N,f_{3,r})$ is minimal for infinitely many $r$. 
		The $q x{+}r$ minimality problem for certain specific $q$ is 
		solved as follows.

		\begin{example} 
			\begin{enumerate}[(i)] 
				\item $(q=1)$ Let $q=1$ and $r=1$. 
				For every positive odd integer $n>1$, it follows that 
				\begin{align*} 
					(f_{1,1})^{2}(n)=(n+1)/2 < n 
				\end{align*} 
				and $\orb(n;f_{1,1})$ has a positive odd integer less than $n$. 
				Since $\N$ has the minimum element $1$, this implies that 
				$1 \in \orb(n;f_{1,1})$ for every $n \in \N$. 
				Therefore, $(\N,f_{1,1})$ is minimal.

				Let $r>1$. 
				If $n$ is an odd positive integer such that $n < r$, then 
				\begin{align*} 
					f_{1,r}^{2}(n)=(n+r)/2 < r. 
				\end{align*} 
				This implies that every odd integer in $\orb(n;f_{1,r})$ is 
				less than $r$. 
				On the other hand, $f_{1,r}(r)=2r$ and $f_{1,r}^{2}(r)=r$, 
				and hence $\orb(r;f_{1,r})=\{r,2r\}$. 
				Therefore, $\orb(n;f_{1,r}) \cap \orb(r;f_{1,r}) = \emptyset$. 
				Thus, $(\N,f_{1,r})$ is not minimal.

				\item $(q=5)$ Let $q=5$ and $r=1$. 
				Since 
				\begin{align*} 
					\orb(1;f_{5,1})=&\{1, 6, 3, 16, 8, 4, 2\}, \\ 
					\orb(13;f_{5,1})=&\{13, 66, 33, 166, 83, 416, 
					208, 104, 52, 26\}, \\ 
					\orb(17;f_{5,1})=&\{17, 86, 43, 216, 108, 54, 27, 136, 68, 34\}, 
				\end{align*} 
				the dynamical system $(\N,f_{5,1})$ is not minimal. 
				According to Theorem \ref{ThmQXR}, for every positive odd 
				integer $r$, the dynamical system $(\N,f_{5,r})$ is not minimal.

				\item $(q=181)$ Let $q=181$ and $r=1$. 
				Since 
				\begin{align*} 
					\orb(27;f_{181,1})=\{&27, 4888, 2444, 1222, 611, 110592, 
					55296, 27648, 13824, 6912, 3456, \\ 
					& 1728, 864, 432, 216, 108, 54\}, \\ 
					\orb(35;f_{181,1})= \{&35, 6336, 3168, 1584, 792, 396, 198, 
					99, 17920, 8960, 4480, 2240, \\ & 1120, 560, 280, 140, 70\}, 
				\end{align*} 
				the dynamical system $(\N,f_{181,1})$ is not minimal. 
				According to Theorem \ref{ThmQXR}, the dynamical system 
				$(\N,f_{181,r})$ is not minimal for every positive odd integer $r$. 
			\end{enumerate} 
		\end{example}

		Finally, we connect our dynamical analysis of the $q x{+}r$ problem with 
		the operator-algebraic framework established in Sections 1 and 2. 
		Let $\A$ be the $C^{*}$-algebra associated with $(\N,f_{q,r})$ and let 
		$\I(\A'')$ denote the family of all two-sided closed ideals of the von Neumann 
		algebra $\A''$.

		\begin{theorem} 
		$\Lat(\N,f_{q,r})$, $\Lat\A$, and $\I(\A'')$ are mutually isomorphic. 
		\end{theorem} 
		
		\begin{proof} 
			The $q x{+}r$ function satisfies the total uniqueness condition 
			(\cite[Proposition 4.6]{Mo26AFA}). 
			By Theorem \ref{ThmTotUniCon}, there exists an order-preserving 
			bijection between $\Lat(\N,f_{q,r})$ and $\Lat\A$. 
			Thus, these two complete lattices are isomorphic. 
			
			A closed subspace is reducing for $\A$ if and only if 
			it is reducing for $\A''$. 
			Hence, $\Lat\A=\Lat\A''$. 
			Since $\Lat\A''$ and $\I(\A'')$ are isomorphic, it follows that 
			$\Lat\A$ and $\I(\A'')$ are isomorphic. 
			
			Consequently, $\Lat(\N,f_{q,r})$, $\Lat\A$, and $\Lat\A''$ are 
			mutually isomorphic. 
		\end{proof}

		\begin{corollary} 
		The following are equivalent: 
		\begin{enumerate}[(i)] 
			\item $(\N,f_{q,r})$ is minimal; 
			\item $\A$ is irreducible; 
			\item $\A''$ is a factor. 
		\end{enumerate} 
		\end{corollary} 
		
		\begin{proof} 
			According to the previous theorem, we obtain the conclusion. 
		\end{proof}

	\section{Representations of the Cuntz Algebra} 

		Based on the discussion so far, we only need to consider the $q x{+}r$ 
		minimality problem when $r=1$. 
		For every non-Wieferich number $q$, we will construct a representation of 
		the Cuntz algebra associated with the $q x{+}1$ minimality problem. 
		This generalizes a representation in \cite[Section 4.3]{Mo25AOT} for 
		the Collatz conjecture.

		For the Collatz map $f$, let $\Sigma_{1}, \Sigma_{2}$ be 
		mutually disjoint subsets of $\N$, defined by 
		\begin{align*} 
			\Sigma_{1}=\{n \in \N \mid n \equiv 1,5\pmod{6}\}, \ 
			\Sigma_{2}=f(\Sigma_{1})=\{n \in \N \mid n \equiv 4,16 \pmod{18}\}. 
		\end{align*} 
		Let $\Sigma=\Sigma_{1} \cup \Sigma_{2}$. 
		The Poincar\'{e} map $P$ for $f$ on $\Sigma$ is described in 
		\cite[Section 4.3]{Mo25AOT} as follows: 
		\begin{align*} 
			P(n)= 
			\begin{cases} 
				3n+1,	&	n \equiv 1, 5 		\pmod{6}, \\ 
				n/2,		&	n \equiv 22, 34 	\pmod{36}, \\ 
				n/4,		&	n \equiv 4, 16, 52 	\pmod{72}, \\ 
				n/8,		&	n \equiv 40 		\pmod{144}, \\ 
				n/16,	&	n \equiv 112, 256 	\pmod{288}. 
			\end{cases} 
		\end{align*} 
		$P$ satisfies the boundedness condition because both $P|_{\Sigma_{1}}$ 
		and $P|_{\Sigma_{2}}$ are injections. 
		Furthermore, $P(\Sigma_{1})=\Sigma_{2}$ 
		and $P(\Sigma_{2})=\Sigma_{1} \cup \Sigma_{2}$.

		The $C^{*}$-algebra associated with $(\Sigma,P)$ is isomorphic to 
		$\O_{2}$ and the following are equivalent (see 
		\cite[Proposition 4.3.3, 4.3.4, Theorem 4.3.10]{Mo25AOT}): 
		\begin{enumerate}[(i)] 
			\item The Collatz conjecture holds; 
			\item $(\Sigma,P)$ is minimal; 
			\item The $C^{*}$-algebra associated with $(\Sigma,P)$ is irreducible. 
		\end{enumerate} 
		This shows that the Collatz conjecture is equivalent to a representation of 
		the Cuntz algebra being irreducible.

		Let $q$ be any positive odd integer and let $\A$ be 
		the $C^{*}$-algebra associated with $(\N,f_{q,1})$. 
		Define 
		\begin{align*} 
			\Sigma_{1} &=\{n \in 2\N-1 \mid 2^{m}n \equiv 1 \pmod{q} 
			\text{ for some } m \in \N\}, \\ 
			\Sigma_{2}&=f_{q,1}(\Sigma_{1}), \\ 
			\Sigma&=\Sigma_{1} \cup \Sigma_{2}, 
		\end{align*} 
		and let $P$ be the Poincar\'{e} map for $f_{q,1}$ on $\Sigma$.

		\begin{lemma} \label{LemPoi1} 
			\begin{enumerate}[(i)] 
				\item $P$ is defined on all of $\Sigma_{1} \cup \Sigma_{2}$. 
				\item $P|_{\Sigma_{1}}, P|_{\Sigma_{2}}$ are injections. 
				\item $P(\Sigma_{1})=\Sigma_{2}$. 
			\end{enumerate} 
		\end{lemma} 

		\begin{proof} 
			Since $f_{q,1}(\Sigma_{1})=\Sigma_{2}$, $P(n)=f_{q,1}(n)$ for every 
			$n \in \Sigma_{1}$ and $P$ is defined on the whole $\Sigma_{1}$ 
			and $(iii)$ is obtained.

			For every $n \in \Sigma_{2}$, it holds that $n \equiv 1 \pmod{q}$. 
			There exists an $m \in \N$ such that $n/2^{m}$ is 
			a positive odd integer. 
			Since $n \equiv 1 \pmod{q}$, it follows that $2^{m}(n/2^{m})=n \equiv 1 \pmod{q}$ and 
			$n/2^{m} \in \Sigma_{1}$. 
			Hence, $f_{q,1}^{m}(n)=n/2^{m} \in \Sigma_{1}$. 
			Therefore, $P$ is defined on all of $\Sigma_{2}$. 
			This proves $(i)$.

			According to the previous discussion, for every $n \in \Sigma_{2}$, 
			it follows that $f_{q,1}^{m}(n) \in \Sigma_{1}$ for some $m \in \N$. 
			Since $f_{q,1}(l)=l/2$ for every positive even integer $l$, 
			it holds that $P(n)=n/2^{k}$ for some $k \in \N$. 
			If $P(n)=P(m)$ where $n,m \in \Sigma_{2}$, 
			then there exist $k,l \in \N$ such that 
			\begin{align*} 
				n/2^{k}=P(n)=P(m)=m/2^{l}. 
			\end{align*} 
			When $k>l$, $m=n/2^{k-l}$. 
			It follows that $f_{q,1}^{k-l}(n)=m \in \Sigma_{2}$ and $\tau(n) \neq k$. 
			This is a contradiction. 
			Hence, $P(n) \neq P(m)$. 
			Similarly, $P(n) \neq P(m)$ when $k<l$. 
			Therefore, $k=l$ and $n=P(n)2^{k}=P(m)2^{l}=m$. 
			Thus, $P|_{\Sigma_{2}}$ is an injection. 
			This establishes $(ii)$. 
		\end{proof}

		\begin{lemma} \label{LemPoi2} 
			The following are equivalent: 
			\begin{enumerate}[(i)] 
				\item $P(\Sigma_{2})=\Sigma_{1} \cup \Sigma_{2}$; 
				\item $P$ is a surjection; 
				\item $q$ is a non-Wieferich number. 
			\end{enumerate} 
		\end{lemma} 

		\begin{proof} 
			It is clear that $(i) \implies (ii)$.

			Suppose $(ii)$. 
			Assume that $q$ is a Wieferich number, that is, 
			$q$ and $(2^{l(q)}-1)/q$ are not relatively prime where $l(q)$ is 
			the order of $2$ mod $q$ in $(\Z/q\Z)^{\times}$. 
			By the assumption, $1 \in P(\Sigma_{1} \cup \Sigma_{2})$. 
			Since $P(\Sigma_{1})=\Sigma_{2}$, there is an $n \in \N$ 
			such that $2^{n} \in \Sigma_{2}$ and $P(2^{n})=1$. 
			Since $\Sigma_{2}=P(\Sigma_{1})$ and $P|_{\Sigma_{1}}=f_{q,1}$, 
			$2^{n} \equiv 1 \pmod{q}$ and $n$ is a multiple of $l(q)$.

			Let $m=n/l(q)$. 
			Then, $P^{-1}(2^{n})$ is calculated as follows: 
			\begin{align*} 
				P^{-1}(2^{n}) 
				=\frac{2^{n}-1}{q} 
				=\frac{(2^{l(q)})^{m}-1}{q} 
				=\frac{2^{l(q)}-1}{q}((2^{l(q)})^{m-1}+(2^{l(q)})^{m-2}+\cdots+1). 
			\end{align*} 
			However, $\gcd(\frac{2^{l(q)}-1}{q},q) \neq 1$. 
			$\gcd(\frac{2^{l(q)}-1}{q},q)$ is a factor of $P^{-1}(2^{n})$. 
			Therefore, $P^{-1}(2^{n})$ is not relatively prime to $q$. 
			Hence, $P^{-1}(2^{n})2^{k} \not\equiv 1 \pmod{q}$ for every $k \in \N$. 
			Thus, $P^{-1}(2^{n}) \notin \Sigma_{1}$ and $2^{n} \notin \Sigma_{2}$. 
			This is a contradiction.

			Therefore, $q$ is a non-Wieferich number. 
			This shows that $(ii) \implies (iii)$.

			Assume $(iii)$. 
			For every $n \in \Sigma_{2}$, it holds that $n \equiv 1 \pmod{q}$. 
			Since 
			\begin{align*} 
				\frac{(2^{l(q)})^{m+1}n-1}{q}-\frac{(2^{l(q)})^{m}n-1}{q}
				=(2^{l(q)})^{m}n\frac{(2^{l(q)}-1)}{q} 
			\end{align*} 
			and $q$ is a non-Wieferich number, i.e., $q$ 
			and $\frac{2^{l(q)}-1}{q}$ are relatively prime, 
			\begin{align*} 
				\left\{\frac{(2^{l(q)})^{m}n-1}{q} \mid m=1,2,\cdots,q \right\}
				=\Z/q\Z. 
			\end{align*} 
			This implies that there exists an $m \in \N$ satisfying 
			$2^{m}n \in \Sigma_{2}$. 
			It follows that $\Sigma_{2} \subseteq P(\Sigma_{2})$. 
			Similarly, for every $n \in \Sigma_{1}$, there exists an $m \in \N$
			satisfying $2^{m}n \in \Sigma_{2}$. 
			Thus, $\Sigma_{1} \subseteq P(\Sigma_{2})$.

			Therefore, $P(\Sigma_{2})=\Sigma_{1} \cup \Sigma_{2}$. 
			$(iii) \implies (i)$ is obtained. 
		\end{proof}

		Let $p$ be the orthogonal projection such that 
		\begin{align*} 
			p\H=\overline{\Span\{e_{n} \mid n \in \Sigma\}}. 
		\end{align*} 
		Define $T_{i}$ in $\B(p\H)$ for $1 \leq i \leq 2$ by 
		\begin{align*} 
			T_{i} e_{n}= 
			\begin{cases} 
				e_{P(n)},	&	n \in \Sigma_{i} \\ 
				0,		&	n \notin \Sigma_{i}. 
			\end{cases} 
		\end{align*}

		\begin{proposition}[The Cuntz algebra] 
			When $q$ is a non-Wieferich number, $C^{*}(T_{1},T_{2})$ is 
			isomorphic to $\O_{2}$. 
		\end{proposition} 

		\begin{proof} 
			Set $S_{1}=T_{1}^{*}T_{2}^{*}$ and $S_{2}=T_{2}^{*}$. 
			Let $p_{i} \in \B(p\H)$ be the orthogonal projection satisfying 
			\begin{align*} 
				p_{i}(p\H)=\overline{\Span\{e_{n} \mid n \in \Sigma_{i}\}} 
			\end{align*} 
			for every $1 \leq i \leq 2$. 
			According to Lemma \ref{LemPoi1} and Lemma \ref{LemPoi2}, 
			the following hold: 
			$T_{1}^{*}T_{1}=p_{1}$, 
			$T_{2}^{*}T_{2}=p_{2}=T_{1}T_{1}^{*}$, and 
			$T_{2}T_{2}^{*}=p$. 
			From these relations, the following holds: 
			\begin{align*} 
				&S_{1}^{*}S_{1}=T_{2}T_{1}T_{1}^{*}T_{2}^{*}
				=T_{2}T_{2}^{*}T_{2}T_{2}^{*}=p, \\ 
				&S_{2}^{*}S_{2}=T_{2}T_{2}^{*}=p, \\ 
				&S_{1}S_{1}^{*}+S_{2}S_{2}^{*}=
				T_{1}^{*}T_{2}^{*}T_{2}T_{1}+T_{2}^{*}T_{2}= 
				T_{1}^{*}T_{1}T_{1}^{*}T_{1}+p_{2}=p_{1}+p_{2}=p. 
			\end{align*} 
			Therefore, $S_{1}$ and $S_{2}$ satisfy the Cuntz relation 
			and $C^{*}(S_{1},S_{2})$ is isomorphic to $\O_{2}$. 
			Since $S_{2}^{*}S_{1}^{*}=T_{1}T_{2}T_{2}^{*}=T_{1}T_{1}^{*}T_{1}=T_{1}$ 
			and $S_{2}^{*}=T_{2}$, it follows that $C^{*}(S_{1},S_{2})=C^{*}(T_{1},T_{2})$. 
		\end{proof}

		Let $s_{1}$ and $s_{2}$ be generators of $\O_{2}$. 
		According to the previous theorem, we obtained the following 
		representation of $\O_{2}$ for every non-Wieferich number: 
		\begin{theorem} 
			When $q$ is a non-Wieferich number, there is an isomorphism 
			$\rho_{q}:\O_{2} \to C^{*}(T_{1},T_{2})$ satisfying 
			\begin{align*} 
				\rho_{q}(s_{1})&=T_{1}^{*}T_{2}^{*}, \\ 
				\rho_{q}(s_{2})&=T_{2}^{*}, 
			\end{align*} 
			and $(\N,f_{q,1})$ is minimal if $\rho_{q}$ is irreducible. 
		\end{theorem} 
		
		\begin{proof} 
			By the proof of the previous proposition, $T_{1}^{*}T_{2}^{*}$ and 
			$T_{2}^{*}$ satisfy the Cuntz relation and 
			$C^{*}(T_{1}^{*}T_{2}^{*},T_{2}^{*})=C^{*}(T_{1},T_{2})$. 
			Thus, there exists an isomorphism between the Cuntz algebra 
			$\O_{2}$ and $C^{*}(T_{1},T_{2})$. 
			
			Let $\rho_{q}$ be the isomorphism from $\O_{2}$ to $C^{*}(T_{1},T_{2})$ 
			such that $\rho_{q}(s_{1})=T_{1}^{*}T_{2}^{*}$ and 
			$\rho_{q}(s_{2})=T_{2}^{*}$. 
			If $\rho_{q}$ is irreducible, that is, $C^{*}(T_{1},T_{2})$ is irreducible, 
			then $(\Sigma,P)$ is minimal. 
			
			Let us check that $[\Sigma]=\N$. 
			For every $n \in \N$, there is an odd number $m \in \N$ satisfying 
			$m \sim n$. 
			Since $f_{q,1}(m)=q m+1 \equiv 1 \pmod{q}$, there exists 
			$l \in \Sigma_{1}$ and $k \in \N$ such that $2^{k}l=q m+1$. 
			It follows that $n \in [\Sigma]$ and $[\Sigma]=\N$. 
			
			According to Theorem \ref{ThmIsoPoiMap}, $\Lat(\Sigma,P)$ and 
			$\Lat(\N,f_{q,1})$ are isomorphic. 
			Hence, $(\N,f_{q,1})$ is minimal if and only if 
			$(\Sigma,P)$ is minimal. 
			Therefore, if $\rho_{q}$ is irreducible, then $(\Sigma,P)$ is minimal, and 
			$(\N,f_{q,1})$ is minimal as well. 
		\end{proof}

	\section{Characterization of Mersenne Numbers} 

		In this section, we will examine the relationships between 
		the representations of the Cuntz algebra $\O_{2}$ introduced in 
		the previous section. 
		As a byproduct of this examination, we will provide an operator-algebraic 
		characterization of Mersenne numbers. 
		A natural number $q$ is a Mersenne number if $q=2^{m}–1$ for some positive integer $m$ 
		(in particular, $1=2^{1}-1$ is a Mersenne number, and every Mersenne number is odd). 

		\begin{lemma} 
			If $q$ is not a Mersenne number, then $\rho_{q}(s_{1})$ has 
			no non-zero fixed points. 
		\end{lemma} 

		\begin{proof} 
			Assume that $q$ is not a Mersenne number and $\rho_{q}(s_{1})$ has 
			a non-zero fixed point, denoted by $\xi$.

			Because of $\rho_{q}(s_{1})\xi=\xi$, 
			\begin{align*} 
				\sum_{n \in \Sigma}\innpr{\xi}{e_{n}}\rho_{q}(s_{1})e_{n} 
				=\rho_{q}(s_{1})\xi 
				=\xi 
				=\sum_{n \in \Sigma}\innpr{\xi}{e_{n}}e_{n}. 
			\end{align*} 
			For every $n \in \Sigma$, $\rho_{q}(s_{1})e_{n} \in 
			\{0\} \cup \{e_{n'}\}_{n' \in \Sigma}$. 
			Since $\rho_{q}(s_{1})$ is injective, it follows that 
			\begin{align*} 
				\innpr{\xi}{\rho_{q}(s_{1})^{j}e_{n}}=\innpr{\xi}{e_{n}} 
			\end{align*} 
			for every $j \in \N$ and $n \in \Sigma$. 
			There is an $n \in \Sigma$ such that 
			$\innpr{\xi}{e_{n}} \neq 0$ because $\xi \neq 0$. 
			If $\rho_{q}(s_{1})^{j}e_{n} \neq e_{n}$ for every $j \in \N$, then 
			\begin{align*} 
				\norm{\xi}^{2}=\sum_{n \in \Sigma}|\innpr{\xi}{e_{n}}|^{2}=+\infty. 
			\end{align*} 
			This is a contradiction. 
			Therefore, there must be a $j \in\N$ satisfying 
			$\rho_{q}(s_{1})^{j}e_{n}=e_{n}$. 
			Thus, it follows that $\rho_{q}(s_{1}^{*})^{j}e_{n}=e_{n}$. 
			Let $n'$ be the element in $\Sigma$ such that 
			$\rho_{q}(s_{1}^{*})e_{n}=e_{n'}$. 
			Since $\rho_{q}(s_{1}^{*})=T_{2}T_{1}$ 
			and $\rho_{q}(s_{1}^{*})^{j}e_{n'}=e_{n'}$, it holds that 
			\begin{align*} 
				\hat{n}=\hat{n'}. 
			\end{align*} 
			According to the total uniqueness condition for $P$, $n=n'$. 
			Therefore, 
			\begin{align*} 
				e_{n}=e_{n'}=\rho_{q}(s_{1})e_{n}=e_{\frac{2^{m}n+1}{q}} 
			\end{align*} 
			for some $m \in \N$. 
			Therefore, 
			\begin{align*} 
				&n=\frac{2^{m}n+1}{q} \\ 
				&(q-2^{m})n=1. 
			\end{align*} 
			Consequently, $n=1$ and $q=2^{m}-1$. 
			However, $q$ is not a Mersenne number. 
			This is a contradiction.

			Thus, $\rho_{q}(s_{1})$ has no non-zero fixed points. 
		\end{proof}

		For example, $1$ is a Mersenne number. 
		In this case, $\rho_{1}$ is irreducible. 
		However, $5$ and $181$ are not Mersenne numbers. 
		In these cases, $\rho_{5}$ and $\rho_{181}$ are reducible. 
		Notably, $3$ is a Mersenne number, and there is 
		a non-zero intertwiner between the representations $\rho_{1}$ 
		and $\rho_{3}$, as shown below. 
		Furthermore, the following theorem states that $q$ is a Mersenne number 
		if and only if there is an intertwiner between $\rho_{1}$ and $\rho_{q}$.

		\begin{theorem}[Mersenne number] 
			The following are equivalent: 
			\begin{enumerate}[(i)] 
				\item $q$ is a Mersenne number; 
				\item $\rho_{q}(s_{1})$ has a non-zero fixed point; 
				\item there is a non-zero intertwiner between 
				$\rho_{1}$ and $\rho_{q}$; 
				\item $\rho_{1}$ is unitarily equivalent to a 
				subrepresentation of $\rho_{q}$. 
			\end{enumerate} 
		\end{theorem} 

		\begin{proof} 
			If $(iv)$ holds, meaning that there exists a unitary $u$ such that 
			$u \rho_{1}(s)=\rho_{q}(s)u$ for every $s \in \O_{2}$, then $u$ is 
			a non-zero intertwiner between $\rho_{1}$ and $\rho_{q}$. 
			Therefore, $(iii)$ is obtained.

			Assume that $(iii)$ holds and that $v$ is a non-zero intertwiner 
			such that 
			\begin{align*} 
				v\rho_{1}(s)=\rho_{q}(s)v 
			\end{align*} 
			for every $s \in \O_{2}$. 
			Then, it follows that 
			\begin{align*} 
				v \rho_{1}(s^{*})&=\rho_{q}(s^{*})v \\ 
				(v\rho_{1}(s^{*}))^{*}&=(\rho_{q}(s^{*})v)^{*} \\ 
				\rho_{1}(s^{*})^{*}v^{*}&=v^{*}\rho_{q}(s^{*})^{*} 
			\end{align*} 
			and 
			\begin{align*} 
				\rho_{1}(s)v^{*}&=v^{*}\rho_{q}(s) 
			\end{align*} 
			for every $s \in \O_{2}$. 
			Thus, $v^{*}$ is also a non-zero intertwiner. 
			Because 
			\begin{align*} 
				v^{*}v\rho_{1}(s)=v^{*}\rho_{q}(s)v=\rho_{1}(s)v^{*}v 
			\end{align*} 
			for every $s \in \O_{2}$, it holds that $v^{*}v \in \rho_{1}(\O_{2})'$. 
			Similarly, $v v^{*} \in \rho_{q}(\O_{2})'$.

			Since $\rho_{1}$ is irreducible, $v^{*}v \in \rho_{1}(\O_{2})'=\C I$. 
			This implies that $v^{*}v=\lambda I$ for some $\lambda \in \C$ 
			and $\lambda>0$, because $v \neq 0$ and $v^{*}v$ is positive. 
			Let $u=v/\sqrt{\lambda}$. 
			Therefore, $u$ is a non-zero intertwiner between $\rho_{1}$ 
			and $\rho_{q}$.

			For every $\xi \in \im{\rho_{1}(I)}$, 
			\begin{align*} 
				\norm{u\xi}^{2} 
				=\innpr{u\xi}{u\xi} 
				=\innpr{v\xi}{v\xi}/\lambda 
				=\innpr{v^{*}v\xi}{\xi}/\lambda 
				=\innpr{\xi}{\xi} 
				=\norm{\xi}^{2}. 
			\end{align*} 
			Therefore, $\norm{u \xi}=\norm{\xi}$. 
			Since $uu^{*}=vv^{*}/\lambda$, $vv^{*} \in \rho_{q}(\O_{2})'$, 
			and $u$ is isometric, then $\im{u}$ is a closed reducing 
			subspace for $\rho_{q}(\O_{2})$. 
			Therefore, $\rho_{q}|_{\im{u}}(s)=\rho_{q}(s)|_{\im{u}}$ where 
			$s \in \O_{2}$ is a subrepresentation of $\rho_{q}$ and $u$ is 
			a unitary satisfying $u\rho_{1}(s)=\rho_{q}|_{\im{u}}(s)u$ for 
			every $s \in \O_{2}$. 
			Thus, $\rho_{1}$ is unitarily equivalent to $\rho_{q}|_{\im{u}}$ 
			and $(iv)$ holds.

			To see that $(i)$ is equivalent to $(ii)$, let $q$ be 
			a Mersenne number, i.e., $q=2^{m}-1$ for some $m \in \N$. 
			Since $1 \in \Sigma_{1}$ and $\Sigma_{2}=f_{q,1}(\Sigma_{1})= 
			\{q n+1 \mid n \in \Sigma_{1}\}$, it follows that 
			\begin{align*} 
				P(1)=f(1)=q+1=2^{m} 
			\end{align*} 
			is the minimum element of $\Sigma_{2}$. 
			Hence, for every $1 \leq j < m$, $2^{j} \notin \Sigma_{2}$. 
			Therefore, $P(2^{m})=1$. 
			Thus, $e_{P^{2}(1)}=e_{P(2^{m})}=e_{1}$ and $\rho_{q}(s_{1})e_{1}=e_{1}$. 
			$\rho_{q}(s_{1})$ has a non-zero fixed point and $(i)$ implies $(ii)$. 
			Conversely, for a non-Mersenne number $q$, according to 
			the previous lemma, $\rho_{q}(s_{1})$ has no non-zero fixed points. 
			Therefore, $(ii)$ implies $(i)$.

			Assume $(iv)$ and that $u$ is a unitary and satisfies 
			\begin{align*} 
				u\rho_{1}(s)=\rho_{q}(s)u 
			\end{align*} 
			for every $s \in \O_{2}$. 
			Since $\rho_{1}(s_{1})e_{1}=e_{1}$, then 
			\begin{align*} 
				\rho_{q}(s_{1})u e_{1} 
				=u\rho_{1}(s_{1})e_{1} 
				=u e_{1}. 
			\end{align*} 
			Therefore, $\rho_{q}(s_{1})$ has a non-zero fixed point. 
			Hence, $(iv)$ implies $(ii)$.

			To prove that $(ii)$ implies $(iii)$, we will show that there exists 
			an isometry $v$ such that $v\rho_{1}(s)=\rho_{q}(s)v$ for 
			all $s \in \O_{2}$.

			Let $T_{1}$ and $T_{2}$ be defined by 
			\begin{align*} 
				T_{1}e_{n}= 
				\begin{cases} 
					e_{n+1},	n \equiv 1 \pmod{2}, \\ 
					0,		n \equiv 0 \pmod{2}, 
				\end{cases} 
				T_{2}e_{n}= 
				\begin{cases} 
					0,		n \equiv 1 \pmod{2}, \\ 
					e_{n/2},	n \equiv 0 \pmod{2} 
				\end{cases} 
			\end{align*} 
			where $n \in \N$. 
			For every $n \in \N$, we fix a tuple $I=(i_{1},i_{2},\cdots,i_{k}) \in \{1,2\}^{k}$ 
			(with $I=(1,2)$ when $n=1$) satisfying 
			\begin{align*} 
				T_{i_{k}} T_{i_{k-1}} \cdots T_{i_{1}}e_{n}=e_{1}. 
			\end{align*} 
			Note that $i_{k}=2$ since $e_{1}$ is odd and $T_{1}e_{m}$ is never $e_{1}$. 
			Since $T_{i}$ is a partial isometry for every $1 \leq i \leq 2$,	it holds that 
			\begin{align*} 
				T_{i_{1}}^{*}T_{i_{2}}^{*} \cdots T_{i_{k}}^{*}e_{1}=e_{n}. 
			\end{align*} 
			Let $I(n)$ be the tuple derived from $I$ by replacing every occurrence of the word $12$ with $1$. 
			Since $\rho_{1}(s_{1})=T_{1}^{*}T_{2}^{*}$ and $\rho_{1}(s_{2})=T_{2}^{*}$, 
			it follows that 
			\begin{align*} 
				\rho_{1}(s_{I(n)})e_{1}=e_{n}. 
			\end{align*} 
			If $I(n)=I(m)$, 
			then $e_{n}=\rho_{1}(s_{I(n)})e_{1}=\rho_{1}(s_{I(m)})e_{1}=e_{m}$. 
			Therefore, the map $n \mapsto \rho_{q}(s_{I(n)})e_{1}$ is injective. 
			We can now define an isometry $v$ by 
			\begin{align*} 
				v e_{n}=\rho_{q}(s_{I(n)})e_{1} 
			\end{align*} 
			where $n \in \N$.

			Since $\rho_{1}(s_{1})e_{1}=e_{1}$ and $\rho_{q}(s_{1})e_{1}=e_{1}$, 
			it holds that $v e_{1}=e_{1}$. 
			Therefore, 
			\begin{align*} 
				v \rho_{1}(s_{1})e_{1}&=v e_{1}=e_{1}
				=\rho_{q}(s_{1})e_{1}=\rho_{q}(s_{1})v e_{1}, \\ 
				v \rho_{1}(s_{2})e_{1}&=v e_{2}=\rho_{q}(s_{2})e_{1}
				=\rho_{q}(s_{2})v e_{1} 
			\end{align*} 
			This implies that $v \rho_{1}(s_{I})e_{1}=\rho_{q}(s_{I})v e_{1}$ for 
			every $I \in \{1,2\}^{k}$ where $k \in \N$. 
			Thus, 
			\begin{align*} 
				v \rho_{1}(s_{I})e_{n} 
				&=v\rho_{1}(s_{I})\rho_{1}(s_{I(n)})e_{1} 
				=v\rho_{1}(s_{I}s_{I(n)})e_{1} \\ 
				&=\rho_{q}(s_{I}s_{I(n)})v e_{1} 
				=\rho_{q}(s_{I})\rho_{q}(s_{I(n)})v e_{1} \\ 
				&=\rho_{q}(s_{I})v\rho_{1}(s_{I(n)})e_{1} 
				=\rho_{q}(s_{I})v e_{n} 
			\end{align*} 
			for every $n \in \N$. 
			Therefore, we obtain $v\rho_{1}(s_{I})=\rho_{q}(s_{I})v$.

			Since $\rho_{1}(s_{1})e_{1}=e_{1}$ and $\rho_{q}(s_{1})e_{1}=e_{1}$, 
			it follows that $\rho_{1}(s_{1}^{*})e_{1}=e_{1}$ 
			and $\rho_{q}(s_{1}^{*})e_{1}=e_{1}$. 
			Furthermore, 
			\begin{align*} 
				v\rho_{1}(s_{2}^{*})e_{1}=0
				=\rho_{q}(s_{2}^{*})e_{1}=\rho_{q}(s_{2}^{*})v e_{1}, 
			\end{align*} 
			because $\rho_{1}(s_{2}^{*})e_{1}=0$ and $\rho_{q}(s_{2}^{*})e_{1}=0$. 
			This implies that $v\rho_{1}(s_{I}^{*})e_{1}=\rho_{q}(s_{I}^{*})v e_{1}$ for 
			every $I \in \{1,2\}^{k}$ where $k \in \N$. 
			Similarly, we can verify that 
			$v\rho_{1}(s_{1}^{*})e_{2}=0=\rho_{q}(s_{1}^{*})e_{2}$ and 
			$v\rho_{1}(s_{2}^{*})e_{2}=e_{1}=\rho_{q}(s_{2}^{*})e_{2}$. 
			For every $n \in \N\backslash\{1,2\}$, it holds 
			that $I(n) \neq (1)$ and $I(n) \neq (2)$. 
			When $I(n)=(i_{1},i_{2},\cdots,i_{k})$, $I'=(i_{2},i_{3},\cdots,i_{k})$, 
			and $i_{1}=1$, 
			\begin{align*} 
				&v\rho_{1}(s_{1}^{*})e_{n} 
				=v\rho_{1}(s_{1}^{*})\rho_{1}(s_{I(n)})e_{1} 
				=v\rho_{1}(s_{I'})e_{1} \\ 
				&=\rho_{q}(s_{I'})v e_{1} 
				=\rho_{q}(s_{I'})e_{1} 
				=\rho_{q}(s_{1}^{*}s_{I(n)})e_{1} \\ 
				&=\rho_{q}(s_{1}^{*})\rho_{q}(s_{I(n)})e_{1} 
				=\rho_{q}(s_{1}^{*})v e_{n}. 
			\end{align*} 
			When $i_{1}=2$, 
			\begin{align*} 
				v\rho_{1}(s_{1}^{*})e_{n} 
				=v\rho_{1}(s_{1}^{*}s_{I(n)})e_{1} 
				=0 
				=\rho_{q}(s_{1}^{*}s_{I(n)})e_{1} 
				=\rho_{q}(s_{1}^{*})v e_{n}. 
			\end{align*} 
			Hence, $v\rho_{1}(s_{1}^{*})=\rho_{q}(s_{1}^{*})v$. 
			Similarly, $v\rho_{1}(s_{2}^{*})=\rho_{q}(s_{2}^{*})v$. 
			Therefore, $v\rho_{1}(s)=\rho_{q}(s)v$ for all $s \in \O_{2}$.

			Thus, $(ii)$ implies $(iii)$, and the proof is completed. 
		\end{proof}

		\begin{corollary} 
			If $q$ is a Mersenne number and $q'$ is not, 
			then $\rho_{q}$ and $\rho_{q'}$ are not unitarily equivalent. 
		\end{corollary} 

		\begin{proof} 
			Assume that $\rho_{q}$ and $\rho_{q'}$ are unitarily equivalent, 
			meaning there is a unitary $u$ 
			such that $u\rho_{q}(s)=\rho_{q'}(s)u$ for all $s \in \O_{2}$.

			According to the previous theorem and the assumptions that $q$ is 
			a Mersenne number and $q'$ is not a Mersenne number, 
			$\rho_{q}(s_{1})$ has a non-zero fixed point $\xi$ and 
			$\rho_{q'}(s_{1})$ has no non-zero fixed points. 
			Then, 
			\begin{align*} 
				\rho_{q'}(s_{1})u\xi=u\rho_{q}(s_{1})\xi=u\xi. 
			\end{align*} 
			This shows that $u \xi$ is a fixed point of $\rho_{q'}(s_{1})$. 
			Since $u$ is a unitary, $u \xi \neq 0$. 
			Therefore, $\rho_{q'}(s_{1})$ has a non-zero fixed point, which is 
			a contradiction.

			Thus, $\rho_{q}$ and $\rho_{q'}$ are not unitarily equivalent. 
		\end{proof}

		Note that every Mersenne number is a non-Wieferich number.

		\begin{theorem} 
			When $q$ is a Mersenne number, the following are equivalent: 
			\begin{enumerate}[(i)] 
				\item $(\N,f_{q,1})$ is minimal; 
				\item $\rho_{q}$ is irreducible. 
			\end{enumerate} 
		\end{theorem} 
		
		\begin{proof} 
			When $q$ is a Mersenne number, $1$ is a periodic point of 
			the dynamical system $(\Sigma,P)$. 
			Since $P(1) \in \Sigma_{2}$ and $P^{2}(1)=1 \in \Sigma_{1}$, 
			$P$ satisfies the separating condition 
			(\cite[Definition 5.2.1]{Mo25AOT}). 
			According to Corollary 5.1.9 and Theorem 5.2.4 in \cite{Mo25AOT}, 
			$(\Sigma,P)$ is minimal if and only if 
			$C^{*}(T_{1},T_{2})=\rho_{q}(\O_{2})$ is irreducible. 
			
			By the isomorphism between $\Lat(\Sigma,P)$ and $\Lat(\N,f_{q,1})$, 
			it follows that $(\N,f_{q,1})$ is minimal if and only if $\rho_{q}$ is irreducible. 
		\end{proof}

	\section*{Acknowledgements} 

		I would like to thank Hiroki Matui for his helpful comments on 
		the $q x{+}r$ problem at the seminar on this study. 
		I would also like to thank Hiroshi Ando for suggesting that we examine whether 
		the representation of the Cuntz algebra associated with the Collatz map is semifinite; 
		this suggestion was very motivational.

	\bibliographystyle{siam} 
	\bibliography{bib} 

\end{document}